\documentclass[a4paper,10pt,reqno]{amsart}

\usepackage{amsmath}
\usepackage{amsthm}
\usepackage{amsfonts}
\usepackage{amssymb}
\usepackage{mathrsfs}
\usepackage[shortlabels]{enumitem}
\usepackage{graphicx}
\usepackage{subfigure}
\usepackage{caption}
\usepackage[dvipsnames]{xcolor}
\usepackage{tikz}
\usetikzlibrary{matrix}
\usepackage{mathtools} 
\usepackage{courier} 
\usepackage[T1]{fontenc}  
\usepackage{hyperref}
\usepackage{bm}

\newtheorem{theorem}{Theorem}[section]
\numberwithin{theorem}{section}

\newtheorem{lemma}[theorem]{Lemma}

\theoremstyle{definition}

\numberwithin{equation}{section}

\newcommand{\N}{\mathbb{N}}

\newcommand{\R}{\mathbb{R}}

\newcommand\ee{\mathbf{e}}

\newcommand\cE{\mathcal E}

\newcommand\cM{\mathcal M}

\newcommand\fa{\mathfrak a}

\newcommand\eps\varepsilon
\renewcommand\epsilon\varepsilon
\renewcommand\rho\varrho
\newcommand\al\alpha
\newcommand\la\lambda

\newcommand\ds\displaystyle
\newcommand\ov\overline

\newcommand\p\partial

\newcommand{\rd}{\mathrm{d}}

\DeclareMathOperator{\Div}{div}
\DeclareMathOperator{\curl}{curl}

\newcounter{counter_a}

\DeclarePairedDelimiter{\norma}{\lVert}{\rVert}

\author[F.~Ferraresso]{Francesco Ferraresso}
\address{Department of Computer Science,
University of Verona, 
Strada Le Grazie 15, 
Verona 37134,
Italy }
\email{francesco.ferraresso@univr.it}

\author[M.~ Marletta]{Marco Marletta}
\address{School of Mathematics,
Cardiff University, Abacws,
Senghennydd Road, Cathays,
Cardiff CF24 4AG, UK}
\email{MarlettaM@cardiff.ac.uk}

\date{\today}

\thanks{}
\usepackage[update,prepend]{epstopdf}

\title[Comparing Maxwell and Laplacian spectra]{Comparing Maxwell and Laplacian least spectral points}

\begin{document}

\begin{abstract}
Assuming that the least spectral point of the Dirichlet Laplacian $\la_1$ in an open set $\Omega \subset \R^3$ is positive, we show that least spectral point $\alpha_1$ of the $\curl\curl$ operator is strictly less than $\la_1$.
\end{abstract}

\maketitle

\section{Introduction}
Let $\Omega$ be an open set of $\R^3$. In this short note we are interested in comparing the least spectral point $\la_1$ of the Dirichlet Laplacian $- \Delta_D$, defined as the unique selfadjoint operator associated with the quadratic form
\begin{equation}\label{eq:DirLapl}
q_D(v) = \int_\Omega |\nabla v|^2\, dx, \quad v \in \dot{H}^1_0(\Omega) = \overline{C^\infty_c(\Omega)}^{||\nabla \cdot||_{L^2(\Omega)}},
\end{equation}
and the least spectral point $\alpha_1$ of the second order solenoidal time-harmonic Maxwell operator $\cM = \curl \curl$, defined as the unique selfadjoint operator associated with
\begin{equation}\label{eq:curlcurl}
q_{\cM}(u) = \int_\Omega |\curl u|^2 \, dx, \quad u \in X_{N0}(\Omega) := H_0(\curl, \Omega) \cap H(\Div 0, \Omega),
\end{equation}
where $H_0(\curl, \Omega) = \overline{C^\infty_c(\Omega)^3}^{\norma{\cdot}_{H(\curl, \Omega)}}$ and $H(\Div0, \Omega) = \{ u \in L^2(\Omega)^3 : \: (u, \nabla \varphi ) = 0, \varphi \in \dot{H}^1_0(\Omega) \}$. From the variational principle we have
\[
\la_1 = \inf_{v \in \dot{H}^1_0(\Omega)} \frac{\int_\Omega |\nabla v|^2}{\int_\Omega |v|^2}, \quad \alpha_1 = \inf_{u \in X_{N0}(\Omega)} \frac{\int_\Omega |\curl u|^2}{\int_\Omega |u|^2}.
\]
Note that these infima are generally not attained.

In quasi-conical domains $\Omega$, that is open sets containing a sequence of disjoint balls of arbitrarily large radius, it was recently established in \cite{FM26} that
\[
\alpha_1 = \la_1 = 0.
\]
When $\la_1 > 0$ instead, all the explicitly computable cases (see e.g., \cite{ABMW19}) confirm the validity of $\alpha_1 < \la_1$. In the case where $\Omega$ is a bounded Lipschitz domain, so that the spectra of $- \Delta_D$ and $\cM$ are both made of discrete eigenvalues, the remarkable article \cite{Ro25} establishes the stronger conclusion
\[
\alpha_3 < \la_1, \qquad \alpha_{2k +1} \leq \la_k, \quad k \in \N;
\]
the proof of this result is based on a `quantitative' variational principle for the eigenvalues, where comparing the dimensions of the kernels of $\cM$, of $-\Delta_D$ and of the relative Hodge Laplacian $\curl \curl - \nabla \Div$ allows one to deduce inequalities with a shift of the eigenvalue index. This fundamental idea can be applied to prove analogous results for the Hodge Laplacian on differential forms in the Riemannian setting, see e.g., \cite{Mu26}. Despite the importance of this variational principle, the techniques developed in \cite{Ro25} do not directly generalise to the unbounded case, and not even to the case of bounded domains of lower regularity. The difficulty here is that if $\alpha_1$ and $\la_1$ are not attained, then no counting argument on the dimension of the kernels can work. Nevertheless, we prove the following result.

\begin{theorem}\label{thm:main}
Let $- \Delta_D$ be the Dirichlet Laplacian in $L^2(\Omega)$ as defined in \eqref{eq:DirLapl} and let $\la_1 = \inf \sigma(-\Delta_D)$. Let $\alpha_1 = \inf \sigma(\cM)$, where $\cM$ is defined via its quadratic from $q_{\cM}$ as in \eqref{eq:curlcurl}. In any open set $\Omega$ of $\R^3$, the following holds:
\[ \textup{if $\la_1 = \la_1(\Omega) > 0$, \:\: then $\alpha_1 < \la_1$.} \]
\end{theorem}

The proof of Theorem \ref{thm:main} starts from  the following trivial, yet fundamental observation: minimizing sequences $(f_n)_n$ for $\la_1 > 0$ can be assumed without loss of generality to be nonnegative. We first lift $(f_n)_n$ to a new sequence of vector fields $(u_{n,j})_{n \in \N}$, $j = 1,2,3$, $u_{n,j}\in X_{N0}(\Omega)$ that are therefore admissible competitors in the variational formulation for $\alpha_1$. This allows one to estimate the product of $\alpha_1$ and a defect term involving partial derivatives of $f_n$ from above by $2 \la_1$. The defect term can be estimated from below in terms of the energy of $- \Delta_{\R^3}$ along the sequence $(-\Delta_{\R^3} + \la_1)^{-1} \cE_0 (\p_j f_n)$, exploiting the fact that $H^1_0(\Omega) \subset H^1(\R^3)$. Finally, if one assumes for a contradiction $\la_1 \leq \alpha_1$, then the previous inequality would imply the existence a sequence $(w_n)_n \subset H^2(\R^3)$, $w_n \geq 0$, $\norma{w_n}_{L^2(\R^3)} \to 1$ and $\norma{(- \Delta_{\R^3} - \la_1)w_n}_{L^2(\R^3)} \to 0$, as $n \to + \infty$.\\
If the $w_n$ were one of the standard choices of singular sequences for $\la_1$ then they would behave as a modified wave of 
frequency $\sqrt{\la_1}$, making non-negativity impossible. We prove that this impossibility is true in general
by establishing the following nontrivial uniform lower bound for $- \Delta_{\R^3} - \la_1$ in $H^2_+(\R^3) = \{ u \in H^2(\R^3) : u \geq 0\}$: there exists $c > 0$ such that, for all $\la > 0$, 
\begin{equation}\label{eq:uncertainty}
\norma{(- \Delta_{\R^3} - \la) u}_{L^2(\R^3)} \geq c \la \norma{u}_{L^2(\R^3)}
\end{equation}
for all $u \in H^2_+(\R^3)$; the constant $c$ can be chosen equal to $\frac{8}{9 \pi^2}$. For the Schr\"odinger operator, the Agmon-Allegretto-Piepenbrink principle \cite[Corollary 2.4]{LSV09} states that if a nonnegative solution of $(-\Delta + V - \la)u = 0$ exists, then $\la \leq \inf \sigma(-\Delta + V)$. In our situation, the Schr\"odinger operator has constant potential $V = - \la_1$: we have $\inf \sigma(-\Delta + V) = -\la_1$, thus the AAP principle implies that no nonnegative solution of $(- \Delta + V - \la)u = 0$ can exist for $\la > -\la_1$. However, here we need a quantitative bound on the nonexistence of such a nonnegative solution. In the sequel we will refer to \eqref{eq:uncertainty} as the \textit{uncertainty principle} for nonnegative $H^2$-functions. The reason behind this is that if $u \in H^2(\R^3)$ is normalised so that $\norma{u}_{L^2(\R^3)} = 1$, and we define the probability measure $d\mu_u(\xi) = |\hat{u}(\xi)|^2 d\xi$, where $\hat{u}$ denotes the unitary Fourier transform of $u$ in $\R^3$, then \eqref{eq:uncertainty} can be equivalently be written as 
\begin{equation} \label{eq:fourieruncert}
\bigg(\int_{\R^3} ( |\xi|^2 - \la)^2\, d\mu_u(\xi)\bigg)^{\frac12} \geq c \la. \qquad 
\end{equation}
In particular, if we choose $\la = \norma{\nabla u}^2_{L^2(\R^3)} = \int_{\R^3} |\xi|^2 d\mu_u$, and we define the random variable $X(\xi) = |\xi|^2$, then \eqref{eq:fourieruncert} can be written in the perhaps more evoking formula
\[
SD_{\mu_u}(X) \geq c \,{\mathbb E}_{\mu_u}(X),
\]
where $SD_{\mu_u}$ stands for the standard deviation with respect to $\mu_u$. Thus \eqref{eq:uncertainty} implies that the standard deviation of the kinetic energy $X$ is at least a fixed fraction of its mean. In particular, the Fourier transform of a normalised nonnegative $H^2(\R^3)$ function cannot concentrate all of its $L^2$-mass in a shrinking annulus around $\{|\xi|^2 = \la\}$. \\
The idea of the proof of this result of independent interest came to the first author when reading a paper by N. Kuznetsov \cite{Ku22}. There the author uses the following spherical mean formula:
\[
\frac{1}{4 \pi} \int_{\p B(0,1)} u(x + r \xi) \, d\xi = u(x) \frac{\sin(kr)}{kr}, \qquad \Delta u + k^2 u = 0,
\]
that he attributes to Weber \cite{We1868}. The idea is to spherical-average $u \in H^2(\R^3)$; this operation maps $(- \Delta - \la) u$ to an ODE in the radial variable for the spherical average; the solution to the latter should be compared with the exact solution of the Helmholtz equation $- \Delta u - \la u = 0$, via the oscillating function $\frac{\sin(\sqrt{\la}r)}{\sqrt{\la}r}$.

\section{The uncertainty principle for nonnegative $H^2(\R^3)$ functions}

\begin{lemma}\label{lemma:L2HarnackPoincare}
Given $\la > 0$, there exists a constant $c > 0$ such that
\[
\norma{(- \Delta - \la) u}_{L^2(\R^3)} \geq c \la \norma{u}_{L^2(\R^3)}
\]
for all $u \in H^2(\R^3)$, $u \geq 0$.
\end{lemma}
\begin{proof}
Given $r > 0$ define the spherical mean of $u$ by
\[
M_r u (x) := \frac{1}{4 \pi r^2}\int_{\p B(x, r)} u(y) \, d\sigma(y) = \frac{1}{4 \pi} \int_{\p B(0,1)} u(x + r \xi) \, d\sigma(\xi),
\]
We immediately observe that $M_r$ is a contraction in the $L^2$-norm: if $\varphi \in L^2(\R^3)$, Jensen's inequality implies
\[
\begin{split}
|M_r \varphi|^2 \leq M_r |\varphi|^2.
\end{split}
\]
Integrating both hand-sides in $\R^3$ and using Tonelli's theorem gives $\norma{M_r \varphi}_{L^2(\R^3)} \leq \norma{\varphi}_{L^2(\R^3)}$, for all $\varphi \in L^2(\R^3)$. We further have
\[
r^2 \frac{\rd}{\rd r} M_r u = \frac{1}{4\pi} \int_{\p B(x,r)} \frac{\p u}{\p \nu}(y) d \sigma(y) = \frac{1}{4 \pi} \int_{B(x,r)} \Delta u(y) \, dy.
\]
Hence,
\[
\frac{\rd^2}{\rd r^2} M_r u  + \frac{2}{r} \frac{\rd}{\rd r} M_r u = M_r(\Delta u),
\]
or equivalently
\[
\frac{\rd^2}{\rd r^2}(r M_r u) + \la (r M_r u) = - r M_r((-\Delta - \la) u).
\]
As it is not difficult to see that $M_r u \to u$ in $L^2(\R^3)$ as $r \to 0^+$, one deduces that $r M_r u \to 0$ in $L^2(\R^3)$ and 
\[
\frac{\rd}{\rd r}(r M_r u) = \lim_{r \to 0^+} \frac{rM_r u - 0}{r} = \lim_{r \to 0^+} M_r u = u,
\]
in $L^2(\R^3)$. We can then solve this second order Cauchy problem for $r \mapsto r M_r u$. The homogeneous equation $\psi'' + \la \psi = 0$ with $\psi(0) = 0$ and $\psi'(0) = u$ gives
\[
\psi(r) = u \frac{\sin(\sqrt{\la} r)}{\sqrt{\la}},
\]
and therefore the usual variation of constant formula yields
\[
r M_r(u) =  u \frac{\sin(\sqrt{\la} r)}{\sqrt{\la}} - \frac{1}{\sqrt{\la}} \int_0^r s \sin(\sqrt{\la}(r-s)) M_s((-\Delta - \la) u)\, ds,
\]
or equivalently,
\[
(M_r u)(x) = u(x) \frac{\sin(\sqrt{\la} r)}{\sqrt{\la} r} - \frac{1}{\sqrt{\la}r} \int_0^r s \sin(\sqrt{\la}(r-s)) M_s((-\Delta - \la) u)(x)\, ds.
\]
This formula and the contraction property of $M_r$ imply that 
\begin{align}
\bigg\lVert M_r(u) - u \frac{\sin(\sqrt{\la} r)}{\sqrt{\la} r} \bigg\rVert_{L^2(\R^3)}  & \leq \frac{1}{\sqrt{\la}r} \bigg( \int_0^r s ds \bigg) \norma{(-\Delta - \la) u)}_{L^2(\R^3)} \nonumber \\ &  = \frac{r}{2\sqrt{\la}} \norma{(-\Delta - \la) u)}_{L^2(\R^3)}
\end{align}
for all $r > 0$. Choose then $r > 0$ such that $\frac{\sin(\sqrt{\la} r)}{\sqrt{\la} r} = -1$, for instance $r_0 = \frac{3\pi}{2\sqrt{\la}}$, so that $\frac{\sin(\sqrt{\la} r_0)}{\sqrt{\la} r_0} = - \frac{2}{3 \pi}$ . Recalling that $u \geq 0$, hence also $M_r u \geq 0$, we deduce that
\[
\norma{u}_{L^2(\R^3)} \frac{2}{3 \pi} \leq \bigg\lVert M_r(u) + u \frac{2}{3 \pi}  \bigg\rVert_{L^2(\R^3)} \leq \frac{3\pi}{4\la} \norma{(-\Delta - \la) u)}_{L^2(\R^3)},
\]
from which we deduce the claim after rearranging.
\end{proof}

\section{The comparison theorem}
%

\begin{proof}[Proof of Theorem \ref{thm:main}.]
Let $f_n \in H^1_0(\Omega)$, $\norma{f_n}_{L^2(\Omega)} = 1$, $\norma{\nabla f_n}_{L^2(\Omega)}^2 \to \la_1$ be a minimizing sequence for $\la_1 > 0$. Replacing $f_n$ with $|f_n|$ if necessary, we may assume that $f_n \geq 0$ for all $n$. We now divide the proof in several steps. \\[0.1cm]
\textbf{Step 1: Lifting the sequence $(f_n)_n$ to vector fields in $X_{N0}(\Omega)$.} \\
For each coordinate vector $\ee_j$ of $\R^3$, $j = 1,2,3$, define
\[
u_{n,j} = f_n \ee_j - P_\nabla (f_n \ee_j),
\]
where $P_\nabla = \nabla (\Delta_D)^{-1} \Div$ is the orthogonal projection onto gradient fields in $L^2(\Omega)^3$; note that $P_\nabla$ is well-defined for $\la_1 > 0$, and $\nabla H^1_0(\Omega)$ is a closed subspace of $L^2(\Omega)^3$. Then $u_{n,j} \in X_{N0}(\Omega)$ for all $j = 1,2,3$. Moreover, it is not difficult to check that
\[
\norma{u_{n,j}}^2_{L^2(\Omega)^3} = 1 - (\p_j f_n, (- \Delta_D)^{-1} \p_j f_n)_{L^2(\Omega)},
\]
and 
\begin{equation}\label{eq:positive}
(\p_j f_n, (- \Delta_D)^{-1} \p_j f_n)_{L^2(\Omega)} = \norma{\nabla (-\Delta_D)^{-1} \p_j f_n}^2.
\end{equation}
We also have $\curl u_{n,j} = \nabla f_n \times \ee_j$, $j = 1,2,3$. As a side remark, note that $\norma{\curl u_{n,j}}^2_{L^2(\Omega)^3} = \sum_{k \neq j} \norma{\p_k f_n}_{L^2(\Omega)^2} > 0$, otherwise $f_n\in H^1_0(\Omega)$ would depend only on one variable hence $f_n = 0$, which is impossible as $\norma{f_n}_{L^2(\Omega)} = 1$. This also implies a posteriori that $u_{n,j} \neq 0$ as it does not belong to $\nabla H^1(\Omega)$. Using the identity $\norma{\nabla f \times v}_{L^2(\Omega)}^2 + \norma{\nabla f \cdot v}_{L^2(\Omega)}^2 = \norma{\nabla f}_{L^2(\Omega)}^2$, which is valid for all $|v| = 1$ and all $f \in H^1(\Omega)$, we obtain
\[
\sum_{j=1}^3 \norma{\curl u_{n,j}}^2_{L^2(\Omega)^3} = \sum_{j=1}^3 \big(\norma{\nabla f_n}^2_{L^2(\Omega)^3} - \norma{\p_j f_n}^2_{L^2(\Omega)}\big) = 2 \norma{\nabla f_n}^2_{L^2(\Omega)^3}.
\]
Since 
\[
\norma{\curl u_{n,j}}^2_{L^2(\Omega)^3} \geq \alpha_1 \norma{u_{n,j}}^2_{L^2(\Omega)^3},
\]
we further deduce that
\begin{equation}\label{eq:mainestimate}
\alpha_1 \bigg( 3 - \sum_{j=1}^3 (\p_j f_n, (- \Delta_D)^{-1} \p_j f_n)_{L^2(\Omega)} \bigg) \leq 2 \norma{\nabla f_n}^2_{L^2(\Omega)^3}.
\end{equation}
\textbf{Step 2: Estimating the defect $\sum_{j=1}^3 (\p_j f_n, (- \Delta_D)^{-1} \p_j f_n)_{L^2(\Omega)}$.} \\
Let us set for simplicity $\p_j f_n = f$, and let us estimate $(f, (- \Delta_D)^{-1} f)_{\Omega}$. Set $w = (- \Delta_D)^{-1} f$, so 
\begin{equation}\label{eq:fw}
(f, (- \Delta_D)^{-1} f)_{\Omega} = (-\Delta_D w, w)_{\Omega} = \norma{\nabla w}^2_\Omega.
\end{equation}
Let us now denote by $\cE_0$ the extension by zero operator from $L^2(\Omega)$ to $L^2(\R^3)$. Let us further define $W \in L^2(\R^3)$ to be the solution of
\[
- \Delta W + \la_1 W = \cE_0 f, \quad \textup{in $\R^3$.}
\]
We now use a comparison trick inspired by \cite[Theorem VI.2.21]{Kato}. Define the form in $H^1(\R^3)$ by
\[
\fa_{\lambda_1}(u,v) = (\nabla u, \nabla v) + \la_1 (u,v), \qquad u,v \in H^1(\R^3).
\]
Then, recalling \eqref{eq:fw} we have
\[
\norma{\nabla w}^4_{L^2(\Omega)} = [(f,w)_\Omega]^2 = |\fa_{\lambda_1}(W, \cE_0 w)|^2 \leq \fa_{\lambda_1}(W, W)\fa_{\lambda_1}(\cE_0 w, \cE_0 w),
\]
where in the last inequality we used the Cauchy-Schwarz inequality with respect to the inner product induced by $\fa_{\la_1}$. But
\[
\begin{split}
&\fa_{\lambda_1}(W, W) = (\cE_0 f, W), \\
&\fa_{\lambda_1}(\cE_0 w, \cE_0 w) = (f, w)_\Omega + \la_1 \norma{w}^2_{\Omega} \leq (f, w)_\Omega + \norma{\nabla w}^2_{\Omega} = 2(f,w)_\Omega.
\end{split}
\]
Thus,
\[
(f,w)^2_\Omega \leq 2(\cE_0 f, W)(f,w)_\Omega,
\]
and we conclude that $(f,w)_\Omega \leq 2(\cE_0 f, W)$,
or in more explicit notation
\begin{equation}\label{eq:estOmegaR3}
(f, (- \Delta_D)^{-1} f)_\Omega \leq 2 (\cE_0 f, (- \Delta_{\R^3} + \la_1)^{-1} \cE_0 f).
\end{equation}
Going back to the original variables $f = \p_j f_n$ we see that
\[
(\p_j f_n, (- \Delta_D)^{-1} \p_j f_n)_\Omega \leq 2 (\cE_0 \p_j f_n, (- \Delta_{\R^3} + \la_1)^{-1} \cE_0 \p_j f_n).
\]
We now note that $\cE_0 \p_j f_n = \p_j \cE_0 f_n$, and 
\[
\sum_{j=1}^3(\p_j \cE_0 f_n, (- \Delta_{\R^3} + \la_1)^{-1} \p_j \cE_0 f_n) = (\cE_0 f_n, (- \Delta_{\R^3})(- \Delta_{\R^3} + \la_1)^{-1} \cE_0 f_n)
\]
because $(- \Delta_{\R^3} + \la_1)^{-1}\p_j \cE_0 f_n = \p_j (- \Delta_{\R^3} + \la_1)^{-1} \cE_0 f_n$ as in $\R^3$ we have no boundary conditions. \\[0.1cm]
\noindent \textbf{Step 3. Construction of a normalised nonnegative sequence $(w_n)_n$ with $(- \Delta_{\R^3} - \la_1)w_n \to 0$.} \\
Assume for a contradiction that $\la_1 \leq \alpha_1$. Since $(- \Delta_{\R^3})(- \Delta_{\R^3} + \la_1)^{-1} = I - \la_1(- \Delta_{\R^3} + \la_1)^{-1} $, 
\[
\sum_{j=1}^3 (\p_j f_n, (- \Delta_D)^{-1} \p_j f_n)_\Omega \leq 2 - 2 \la_1 (\cE_0 f_n, (- \Delta_{\R^3} + \la_1)^{-1} \cE_0 f_n),
\]
hence, $3 - \sum_{j=1}^3 (\p_j f_n, (- \Delta_D)^{-1} \p_j f_n)_\Omega \geq 1 + 2 \la_1 (\cE_0 f_n, (- \Delta_{\R^3} + \la_1)^{-1} \cE_0 f_n)$. Combining this estimate and \eqref{eq:mainestimate} we obtain
\begin{equation}\label{eq:mainestimate2}
(\cE_0 f_n, (- \Delta_{\R^3} + \la_1)^{-1} \cE_0 f_n) \leq \frac{\norma{\nabla f_n}^2_{L^2(\Omega)^3}}{\la_1^2} - \frac{1}{2\la_1}.
\end{equation}
Define now 
\[
w_n = 2 \la_1 (- \Delta_{\R^3} + \la_1)^{-1} \cE_0 f_n, \qquad n \in \N.
\]
We first note that since $\cE_0 f_n \geq 0$ and $w_n \in H^2(\R^3)$, we must have $w_n \geq 0$; this can be proved directly by multiplying times $w_n^-$ in the equation $- \Delta w_n + \la_1 w_n = 2 \la_1 \cE_0 f_n \geq 0$ in $\R^3$ and integrating by parts. We note explicitly that $w_n$ solves the problem
\begin{equation}\label{eq:eqwn}
(\nabla w_n, \nabla \varphi) + \la_1 (w_n, \varphi) = 2 \la_1 (\cE_0 f_n, \varphi), \qquad \varphi \in H^1(\R^3), \: n \in \N.
\end{equation}
Moreover,
\[
- \Delta w_n - \la_1 w_n = - \Delta w_n + \la_1 w_n - 2\la_1 w_n = 2 \la_1 (\cE_0 f_n - w_n),
\]
and the right-hand side tends to zero in $L^2(\R^3)$ because, using repeatedly \eqref{eq:eqwn}, we have
\[
\begin{split}
&\norma{\nabla(\cE_0 f_n - w_n)}^2_{L^2(\R^3)} + \la_1 \norma{\cE_0 f_n - w_n}^2_{L^2(\R^3)} \\
&= \norma{\nabla f_n}^2_{L^2(\Omega)} + \la_1 - 2 (\nabla \cE_0 f_n, \nabla w_n) - 2\la_1 (\cE_0 f_n, w_n) \\
&\hspace{5.82cm}+ \norma{\nabla w_n}^2_{L^2(\R^3)} + \la_1 \norma{w_n}^2_{L^2(\R^3)} \\
&= \norma{\nabla f_n}^2_{L^2(\Omega)} + \la_1 - 4 \la_1 (\cE_0 f_n, \cE_0 f_n) + 2 \la_1 (\cE_0 f_n, w_n) \\
&= \norma{\nabla f_n}^2_{L^2(\Omega)} - 3 \la_1 + 2\la_1 (\cE_0 f_n, w_n) \\
&\leq 5 ( \norma{\nabla f_n}^2_{L^2(\Omega)} - \la_1) \to 0
\end{split}
\]
as $n \to + \infty$, where in the last inequality we used \eqref{eq:mainestimate2}. We have therefore constructed a sequence $(w_n)_n \subset H^2(\R^3)$ with the following properties:
\[
\norma{w_n}_{L^2(\R^3)} \to 1, \quad w_n \geq 0, \quad \norma{(-\Delta_{\R^3} - \la_1) w_n}_{L^2(\R^3)} \to 0.
\]
This is not possible due to Lemma \ref{lemma:L2HarnackPoincare}. This contradiction proves that $\alpha_1 < \lambda_1$.


\end{proof}

\section{Conclusions and final remarks}
\noindent $\bullet$ The inequality $\alpha_1 < \la_1$ implies that the least spectral point $\eta_1 = \min \{\alpha_1, \la_1\}$ of the relative Hodge Laplacian $\Delta_{\rm rel} := \curl \curl - \nabla \Div$ (understood in weak sense via its form) acting in $X_N(\Omega) = H_0(\curl, \Omega) \cap H(\Div, \Omega)$ always coincides with $\alpha_1$. It would therefore be interesting to generalise the inequality $\alpha_1 < \la_1$ to $p$-differential forms in arbitrary dimension $n$. By Hodge duality, and the standard relations between forms of different degrees, one can further deduce information on the least spectral point of the absolute Hodge Laplacian acting on $(n-p)$-forms; we refer to \cite{MR2052829, MR2020035} for more information on the Hodge Laplacian on manifolds.\\[0.05cm]
$\bullet$ In the case that $\la_1 > 0$ is an isolated eigenvalue of finite multiplicity, and there exist 3 discrete Maxwell eigenvalues $\alpha_1 \leq \alpha_2 \leq \alpha_3$ below the essential spectrum, a more direct (yet not completely trivial) argument based on Rohleder's technique implies that $\alpha_3 < \la_1$. Thus, the conclusion of Theorem \ref{thm:main} can be strengthened in such a situation. Note that, even when $\Omega$ is a bounded domain that is not Lipschitz, in general $\alpha_1$ is not a discrete eigenvalue.\\[0.05cm]
$\bullet$ If $\Omega$ is such that $\la_1(\Omega) = 0$ it seems that we cannot say anything about $\alpha_1(\Omega)$. However, an argument similar to Step 1 in the proof of Theorem \ref{thm:main} gives immediately that $\la_1(\Omega) = 0$ implies $\alpha_1(\Omega)  = 0$. To see this, let $(f_n)_n \subset C^\infty_c(\Omega)$ be such that $\norma{f_n}_{L^2(\Omega)} = 1$ and $\norma{\nabla f_n}_{L^2(\Omega)} \to 0$ as $n \to +\infty$. Such a sequence exists as $C^\infty_c(\Omega)$ is a core for the Dirichlet Laplacian. Define as in Step 1 of the proof of Theorem \ref{thm:main} the vector fields 
\[
u_{n,j} = (I - P_\nabla) (f_n \ee_j), \quad n \in \N, \: j \in \{1,2,3\},
\]
where now $P_\nabla$ is the orthogonal projection onto the closure of $C^\infty_c(\Omega)$ with respect to the norm $\norma{\nabla \cdot}_{L^2(\Omega)}$. By definition of orthogonal projection
\[
\norma{u_{n,j}}_{L^2(\Omega)^3} = \inf_{\phi \in C^\infty_c(\Omega)} \norma{f_n \ee_j - \nabla \phi}_{L^2(\Omega)^3}.
\]
On the other hand, for $\Phi =(\phi_1, \phi_2, \phi_3) \in C^\infty_c(\Omega)^3$ we claim that
\begin{equation}\label{eq:squares}
\sum_{j=1}^3  \norma{f_n \ee_j - \nabla \phi_j}_{L^2(\Omega)^3}^2 = 2 \norma{f_n}^2_{L^2(\Omega)} + \norma{f_n - \Div \Phi}^2_{L^2(\Omega)} + \norma{\curl \Phi}_{L^2(\Omega)^3}^2.
\end{equation}
To establish \eqref{eq:squares}, note that
\[
\norma{f_n \ee_j - \nabla \phi_j}_{L^2(\Omega)^3}^2 = \norma{f_n \ee_j}_{L^2(\Omega)^3}^2 + \norma{\nabla \phi_j}_{L^2(\Omega)^3}^2 - 2 (f_n \ee_j, \nabla \phi_j),
\]
and $\sum_{j=1}^3  \norma{\nabla \phi_j}_{L^2(\Omega)^3}^2 = \norma{\Div \Phi}^2_{L^2(\Omega)} + \norma{\curl \Phi}^2_{L^2(\Omega)^3}$, so
\[
\begin{split}
\sum_{j=1}^3 \norma{f_n \ee_j - \nabla \phi_j}_{L^2(\Omega)^3}^2 = \sum_{j=1}^3 \big[\norma{f_n \ee_j}_{L^2(\Omega)^3}^2 &- 2 (f_n , \p_j \phi_j)\big]\\
&+  \norma{\Div \Phi}^2_{L^2(\Omega)} + \norma{\curl \Phi}^2_{L^2(\Omega)^3},
\end{split}
\]
and $\sum_{j=1}^3(f_n , \p_j \phi_j) = (f_n, \Div \Phi)$, from which we deduce \eqref{eq:squares} after rearranging. Taking the infimum over all possible $\Phi = (\phi_1, \phi_2, \phi_3)\in C^\infty_c(\Omega)^3$ in \eqref{eq:squares} yields 
\[
\sum_{j=1}^3 \norma{u_{n,j}}^2_{L^2(\Omega)^3} =\sum_{j=1}^3  \inf_{\phi_j \in C^\infty_c(\Omega)} \norma{f_n \ee_j - \nabla \phi_j}^2_{L^2(\Omega)^3} \geq 2 \norma{f_n}_{L^2(\Omega)}^2.
\]
Thus, each $u_{n,j} \in X_{N0}(\Omega)$ and $\curl u_{n,j} = \nabla f_n \times \ee_j$, so
\[
2 \alpha_1 \norma{f_n}^2_{L^2(\Omega)} \leq \alpha_1 \sum_{j=1}^3 \norma{u_{n,j}}^2_{L^2(\Omega)^3} \leq \sum_{j=1}^3 \norma{\curl u_{n,j}}^2_{L^2(\Omega)^3} \leq 2 \norma{\nabla f_n}^2_{L^2(\Omega)}.
\]
By taking the limit as $n \to +\infty$, we obtain $\alpha_1(\Omega) = 0$.\\[0.05cm]
$\bullet$ We finally observe that a much more challenging problem is to estimate $\alpha_1(\Omega)$ \textit{from below} in a general open set $\Omega \subset \R^3$, even in the case when $\alpha_1$ is attained. One of the problems is that removing an arbitrarily small ball from a bounded Lipschitz open set $\Omega$ makes $\alpha_1$ collapse to zero. Similarly, one can construct unbounded Lipschitz domains $\Omega = \{ (\bar{x}, z) \in \R^2 \times (1, + \infty) : \bar{x} \in D_z\}$, where $D_z$ is a Lipschitz section varying with $z$, where $\alpha_1(\Omega) = 0$ even though $\p \Omega$ is connected and each section $D_z$ is simply connected. Thus, one needs to restrict the admissible class of domains $\Omega$. If $\Omega$ is convex and bounded, from \cite[Theorem 1.1]{MR2746665} it is possible to deduce that the first Maxwell eigenvalue is always bounded from above and from below by a multiple of $D_2(\Omega)^{-2}$, where $D_2(\Omega)$ is the second longest semiaxis of the John ellipsoid of $\Omega$. In bounded, convex Lipschitz domains $\Omega$ one also has inequality $\mu_2(\Omega) \leq \alpha_1(\Omega)$, where $\mu_2(\Omega) > 0$ is the first positive Neumann Laplacian eigenvalue in $\Omega$,  established for instance in \cite{MR3268163}. Weakening the convexity assumption in these lower bounds for $\alpha_1$ seems very complicated, and we refer to \cite{MR5076746} for a few recent results in this direction.

\section*{Acknowledgements}
The authors would like to thank the Isaac Newton Institute for the Mathematical Sciences, Cambridge, for support and hospitality
during the programmes on Geometric Spectral Theory and Applications and on Operator Methods in Dynamics,  where parts of the 
research in this article was undertaken. The work was supported by EPSRC grant EP/Z000580/1. The first author is a member of the GNAMPA (Gruppo Nazionale per l'Analisi Matematica, la Probabilit\`a, e le loro applicazioni) of the INdAM (Istituto Nazionale di Alta Matematica), and gratefully acknowledges the financial support of GNAMPA via the project CUP E53C25002010001. 
The work of the second author was partially supported by the Simons Foundation, Award SFI-MPS-T-Institutes-00006117.

\section*{AI usage disclosure}
Step 2 of the proof of Theorem \ref{thm:main} was initially suggested to the first author by an interaction with ChatGPT Sol 6.1. However, the proof was so involved that it was difficult to understand. At that point the authors realised that the Kato comparison trick was a much better and faster way to reach the same conclusion. No other AI-suggestion was used in the article.

\bibliographystyle{abbrv}

\bibliography{comparisonbib}

\end{document}